\documentclass[letterpaper,preprint]{article} 
\usepackage{aaai2027}  
\usepackage[hyphens]{url}  
\usepackage{graphicx} 
\usepackage{natbib}  
\usepackage{caption} 
\usepackage{algorithm}
\usepackage{algpseudocodex}

\usepackage{newfloat}
\usepackage{listings}
\DeclareCaptionStyle{ruled}{labelfont=normalfont,labelsep=colon,strut=off} 
\floatstyle{ruled}
\newfloat{listing}{tb}{lst}{}
\floatname{listing}{Listing}

\usepackage{booktabs}

\usepackage{amsmath}
\usepackage{bm}

\title{Sampling Restoration Decisions in Electric Power Distribution Systems}

\title{Sampling Restoration Decisions in Electric Power Distribution Systems}
\author {
    Robert Ferrando\textsuperscript{\rm 1}\corresponding,
    Manuel Garcia\textsuperscript{\rm 1},
    Laurent Pagnier\textsuperscript{\rm 2},\\
    Saif R.~Kazi\textsuperscript{\rm 3},
    Russell Bent\textsuperscript{\rm 3},
    Michael (Misha) Chertkov\textsuperscript{\rm 2}
}
\affiliations {
    \textsuperscript{\rm 1}A-1 Computational Intelligence and Modeling, Los Alamos National Laboratory, Los Alamos, NM 87545, USA\\
    \textsuperscript{\rm 2}Program in Applied Mathematics and Department of Mathematics, University of Arizona, Tucson, AZ 85721, USA\\
    \textsuperscript{\rm 3}T-5 Applied Mathematics and Plasma Physics, Los Alamos National Laboratory, Los Alamos, NM 87545, USA\\
    rferrando@lanl.gov, mjgarcia@lanl.gov, laurentpagnier@arizona.edu, skazi@lanl.gov, rbent@lanl.gov, chertkov@arizona.edu
}

\begin{document}

\maketitle

\begin{abstract}
  The distribution restoration problem is a multi-stage, mixed-integer program that must be solved under critical regimes to minimize load shedding after a disaster which disconnects a distribution feeder's customers from its energy sources. To alleviate the computational challenges of solving this problem, and provide a means of representing and assimilating uncertainty in both load/generation but most importantly in operating conditions, we apply Sampling Decisions, a recently developed Bayesian sampling paradigm, to generate restoration patterns consistent with an optimization-aligned probability distribution. We show on an exemplary feeder that Sampling Decisions provides multiple viable and cost-efficient integer decisions to the distribution system operator while improving solve time.
\end{abstract}

\section{Introduction}
As natural and human disasters increase in frequency and severity, it is critical that electric grid operators are able to perform restoration accurately and efficiently. The underlying distribution system restoration (DSR) problem -- already in its most basic single forecast (deterministic) version -- is a complex mixed-integer program (MIP) with both physical and topological constraints, which is difficult to solve efficiently.

Recent advances in generative sampling methods aim to alleviate the computational burden of integer and nonlinear optimization, as well as their more complex yet practical stochastic and multi-forecast variants. Beyond reducing solve times, these approaches seek to capture uncertainty more comprehensively, enabling decisions that generalize beyond a single deterministic set of grid operating conditions. Illustrative applications include reinforcement learning (RL) for system restoration/shutoff \cite{zhao2026markov,raut2026} and unit commitment \cite{ajagekar2022deep,qin2023optimization}; diffusion models \cite{song2020score} for optimal power flow \cite{hoseinpour2027diffusion} and transmission switching \cite{divito2026learning}; and grid foundation models for diverse time-series generation tasks \cite{hamann2024foundation, puech2024optimal}. However, to the best of our knowledge, no existing schemes sample decisions from a properly defined probability distribution; instead, current methods focus on outputting a single decision for a single-objective, albeit potentially stochastic, optimization/control problem.

The goal of this paper is to demonstrate a generative sampling engine that combines the decision-focused guidance of reinforcement learning, uncertainty awareness of diffusion models, and temporal awareness of foundation models. Sampling Decisions, introduced in \cite{chertkov2026sampling} and inspired by Generative Flow Networks (GFN) \cite{bengio_gflownet_2023}, begins with a prior constructed from historical data, and solves an optimal transport problem to align with a target probability distribution. Rather than sampling from the target distribution in a brute force manner, posterior transition probabilities are used to build decision sequences step by step. In this manner, a large ensemble of decision sequences can be generated quickly. Moreover, and looking at the problem from an optimization perspective, one may then fix the integer part of a MIP to a decision sequence, and solve the simpler, reduced problem. This is not only more efficient, but also more robust, allowing a grid operator to act with awareness of many realizations of uncertainty, including the worst cases and most importantly provide multiple viable decisions to the operator. To the authors' knowledge, this is the first instance of this new generative sampling method being used in this domain.

\section{Distribution System Restoration}\label{sec:problem}

Consider a distribution feeder immediately after a disaster. The system operator must re-close circuit breakers in order to restore power to as much of the grid as quickly as possible. Furthermore, load shedding is controlled by these switching actions - if a section of the grid is surrounded by open switches, or otherwise not connected to some generation source with a grid forming inverter, all loads in that block are shed. The problem may be stated as follows:
\begin{equation}\label{eq:DSR-obj}
\min_{\mathbf{u}} \sum_{t = 0}^T \sum_{d = 1}^D \omega_{d,t} z_{d,t},
\end{equation}

where $t = 0, \dots, T$ are the time steps, usually in intervals of 15 minutes; $d = 1, \dots D$ are loads; $\omega_{d,t} \in \mathbf{R}^+$ are weights assigned to each load to indicate their priority, and $z_{d,t} \in \{0,1\}$ indicates whether or not load $d$ is shed at time $t$. The indicators $z_{d,t}$ are a consequence of the sequence of switching decisions given by $\mathbf{u}$. 

The constraints primarily consist of physical constraints, with power flow typically enforced via the LinDist3Flow approximation \cite{gan2014convex} to AC power flow, though other models may be used. In addition, constraints on the switching pattern $\mathbf{u}$ are imposed, including a maximum number of switch closures per time step (usually one). Finally, topological constraints such as radiality may be included, though we verify radiality after the solution to reduce the computational burden.

The interested reader is referred to \cite{fobes2023declarative,fobes2023quantifying} for a detailed mathematical formulation of the DSR problem, and the associated software \textsc{PowerModelsONM.jl}.

\section{Sampling Decisions}\label{sec:methodology}
Sampling Decisions \cite{chertkov2026sampling} is a general framework to sample from probability distributions of a Gibbs-Boltzmann form. For a ``terminal'' trajectory $s_T$ denoting all decisions made through time $T$, the target distribution to sample from is
\begin{equation}\label{eq:target}
\pi_T(s_T) \propto e^{-E(s_T)},
\end{equation}

where $E(s_T)$ is an ``energy function.'' When sampling integer solutions to optimization problems, $E(s_T)$ should correspond to the optimization objective, so that lower-cost solutions are sampled with higher probability, with added penalty or barrier terms to enforce constraints. 

While Eq.~\eqref{eq:target} is difficult to sample from in high dimension because of its normalization constant, it is easier to sample the decision sequence one step at a time. We may begin with a set of historical sequences $\Gamma = \{\gamma_1, \dots, \gamma_n\}$, from which we recover prior transition probabilities $p_t^{\rm prior}(s_{t+1} | s_t)$, where $s_t$ denotes decisions up to time $t$. The prior, while based on real samples that are optimal and feasible, may not cover the entire set of switch closure sequences in a manner consistent with the target Eq.~\eqref{eq:target}.

As discussed in \cite{chertkov2026sampling}, Sampling Decisions (SD) can also be viewed as an optimal transport problem -- an optimization over probability distributions 
\begin{align}
\min_{\{p_t\}_{t=0}^{T-1}} &\sum_{t=0}^{T-1} \mathbf{E}_{s_t} \Big[D_{\rm KL}\big(p_t(\cdot | s_t) \| p_t^{\rm prior}(\cdot|s_t)\big) \Big] \label{eq:SD}\\
\text{subject to: }  &  {\pi_T(s_T) \propto e^{-E(s_T)}} \nonumber,
\end{align}

seeking posterior transition probabilities that minimize the Kullback-Leibler divergence with the prior and are consistent with the target terminal distribution. The powerful feature of the SD approach, originated from the line of work on the generalized Doob transform \cite{doob_conditional_1957,dai_pra_stochastic_1991,pavon_free_1991}, Path Integral Control \cite{kappen_path_2005}, linearly solvable Markov decision processes \cite{e_todorov_linearly-solvable_2007}, and more recently Path Integral Diffusion \cite{behjoo_harmonic_2025}, is that the optimal transport formulation (\ref{eq:SD}) allows closed-form expressions for the posterior transition probabilities $p_t^*$  
\begin{align}
& p_t^*(s_{t+1}|s_t) = \frac{\sum_{\gamma \in \Gamma} w_\gamma \mathbf{1} (\gamma_t = s_t , \gamma_{t+1} = s_{t+1})}{\sum_{\gamma \in \Gamma} w_\gamma \mathbf{1} (\gamma_t = s_t)} \label{eq:soln} \\
& w_\gamma \doteq e^{-E(\gamma)} / \pi^{\rm prior}_T(\gamma) \nonumber,
\end{align}
where $\pi_T^{\rm prior}$ is the prior terminal distribution built from the prior transition probabilities. 

\subsection{From Prior to Posterior to Optimization}
To generate a set of samples $\Gamma$ to build the prior for the DSR problem, we make use of the maximal load delivery (MLD) formulation in \textsc{PowerModelsONM.jl}. In constructing a switch closure pattern $\gamma$, at each time step, all open switches are closed, and the next switch to be closed is sampled from $\Xi$, with higher probabilities for lower objectives. The procedure is summarized in Algorithm \ref{alg:prior}.

\begin{algorithm}
\begin{algorithmic}[1]
\State $s_0 \leftarrow \emptyset$
\For{$t = 0, \dots, T-1$}
\For{$\xi \in \Xi_t$}
\State $\tilde{s}_{t+1} \leftarrow (s_t, \xi)^\top$ \Comment{Pretend switch is closed.}
\State $C_{\xi} \leftarrow {\tt Cost}(\tilde{s}_{t+1})$ \Comment{Compute load shedding cost.}
\EndFor 
\State $\Pi_{t+1} \leftarrow {\rm normalize}(e^{-C_{\xi} / \tau} \mid \xi \in \Xi_t)$ \Comment{Convert costs to switch closure probabilities.}
\State $\sigma_{t+1} \sim {\rm Categorical}(\Pi_{t+1})$ \Comment{Sample next switch to close.}
\EndFor
\State $s_T \leftarrow (\sigma_0, \sigma_1, \dots, \sigma_T)^\top$ \Comment{Record switch closure pattern.}
\end{algorithmic}
\caption{Prior sample construction.}\label{alg:prior}
\end{algorithm}
\begin{algorithm}
\begin{algorithmic}[1]
\State $s_0 \leftarrow \emptyset$
\For{$t = 0, \dots, T-1$}
\State $s_{t+1} \leftarrow {\rm Categorical}(p_t^*(\cdot|s_t))$ \Comment{Sample next trajectory from posterior probabilities.}
\EndFor
\end{algorithmic}
\caption{Posterior sample construction.}\label{alg:posterior}
\end{algorithm}

The ``temperature'' parameter $\tau$ balances optimality with variance and uncertainty coverage; the lower the temperature, the lower the cost greater the homogeneity of the prior samples. 

Once the prior is constructed, the posterior transition probabilities $p^*$ are computed via Eq.~\eqref{eq:soln}, and posterior sequences are generated with Algorithm \ref{alg:posterior}.

In summary, using Sampling Decisions for optimization involves the following steps:
\begin{enumerate}
\item[{\bf 1.}] {\bf Prior.} Generate prior samples using Algorithm \ref{alg:prior}. Compute $p_t(s_{t+1} | s_t)$ empirically.
\item[{\bf 2.}] {\bf Posterior.} Solve the optimization problem in Eq.~\eqref{eq:SD} and compute posterior transition probabilities $p^*_t(s_{t+1} | s_t)$ with Eq.~\eqref{eq:soln}. Generate posterior samples with Algorithm~\ref{alg:posterior}.
\item[{\bf 3.}]  {\bf Optimization.} Impose the resulting decision sequences on the MIP. Solve the remaining reduced problem.
\end{enumerate}

\section{Numerical Experiments}\label{sec:experiments}
In this section, we apply Sampling Decisions to a DSR problem on a modified version of the IEEE 123-bus feeder\footnote{\url{https://github.com/tdcosim/TDcoSim/tree/master/tdcosim/data/distribution/123Bus}}. This feeder has five switches to close over five time steps, with the option not to close any switches if all switch closures are infeasible. Voltage bounds are set to 0.9-1.1 p.u. The temperature parameter is set to $\tau = 0.01$ to balance coverage with optimality alignment. Computations are performed on a Macbook Pro with 128 GB RAM and M4 Apple Silicon processor. Optimization problems are solved with Gurobi v12.0.3.

\begin{figure}[t]
\centering
\includegraphics[scale=0.45]{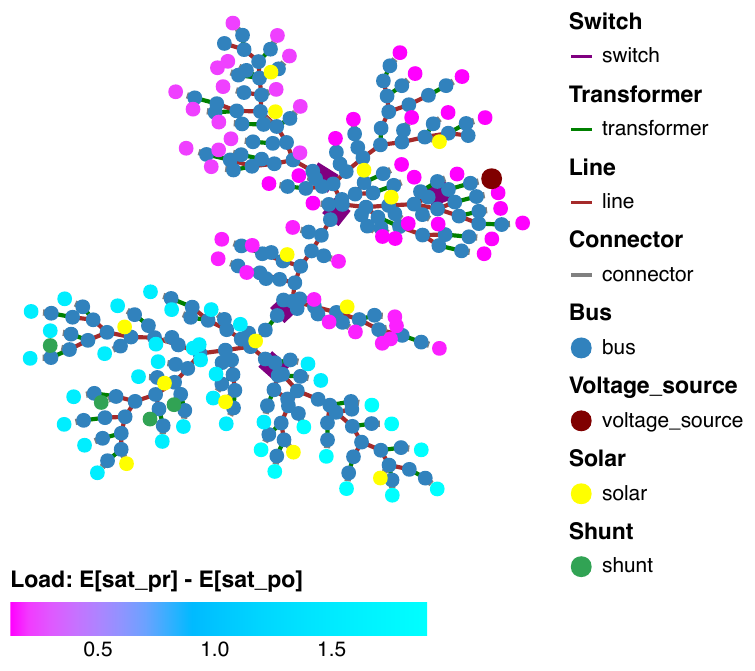}
\caption{The difference between expected time step of load restoration over the prior and posterior samples (with PV units active). Many loads are restored at least one time step faster on average under the posterior than the prior. The network plot is produced using \textsc{PowerPlots.jl} \cite{rhodes2025powerplots}. }\label{fig:DSR}
\end{figure}

We begin by generating $N_s = 500$ prior switching trajectories using Algorithm \ref{alg:prior} (seed=124). The prior trajectories $\gamma$ are assigned weights $w_\gamma$ according to Eq.~\eqref{eq:soln}, with posterior transition probabilities $p_t^*$ subsequently computed. New trajectories $\mathbf{u}$ are computed with Algorithm \ref{alg:posterior} (seed=112). Consistent with operational conventions, one switch is closed per time step. Fig.~\ref{fig:DSR} depicts the network. The mean time step at which each load is restored is computed over the prior and posterior samples, and are denoted by $\mathbf{E}[\text{sat\_pr}]$ and $\mathbf{E}[\text{sat\_po}]$, respectively. The difference is shown for the regime in which all PV units are active\footnote{\url{https://github.com/GRIDAPPSD/Powergrid-Models/tree/develop/models/feeders/OpenDSS/IEEE/IEEE123_PV}}. On average, samples from the posterior restore load to a substantial part of the network at least one time step faster than the prior, indicating that the posterior samples are aligned towards minimizing cumulative load shedding over the time horizon.

\begin{figure}[h]
\centering
\includegraphics[scale=0.3]{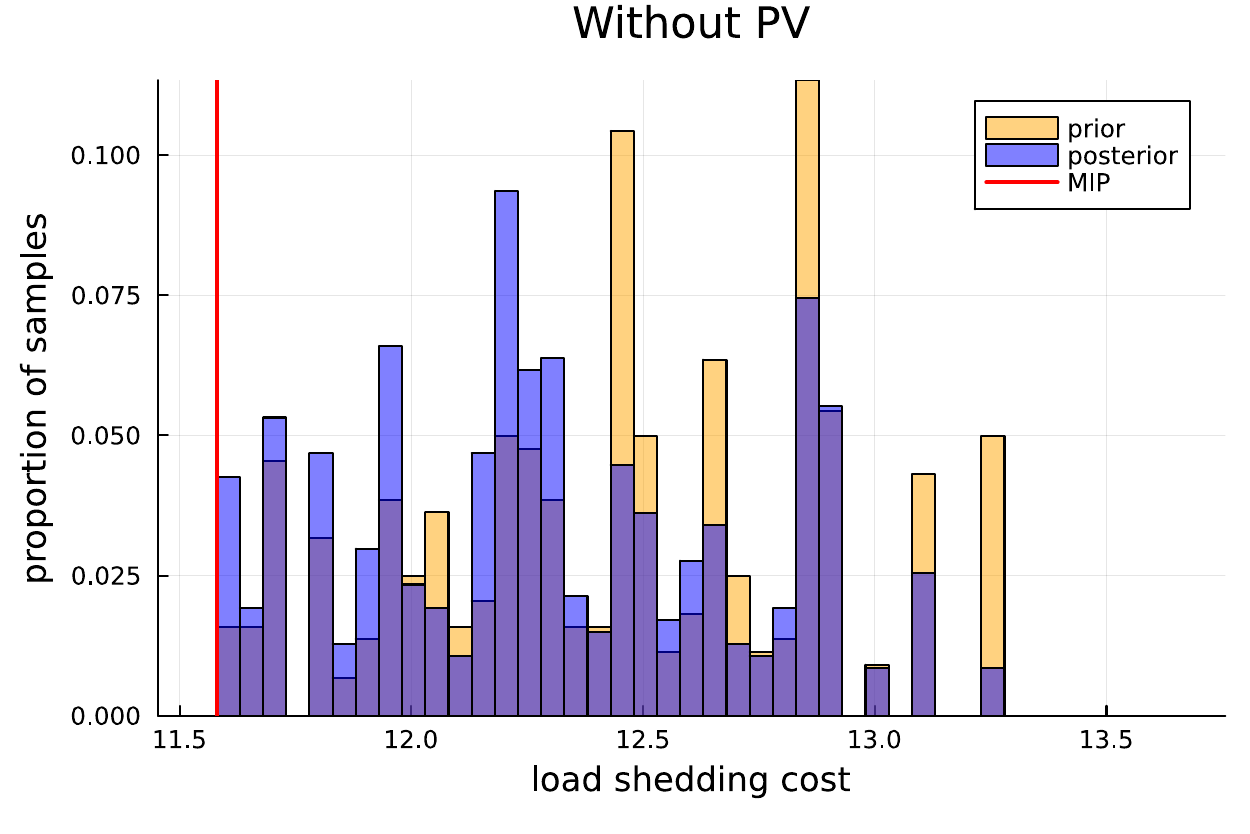}
\includegraphics[scale=0.3]{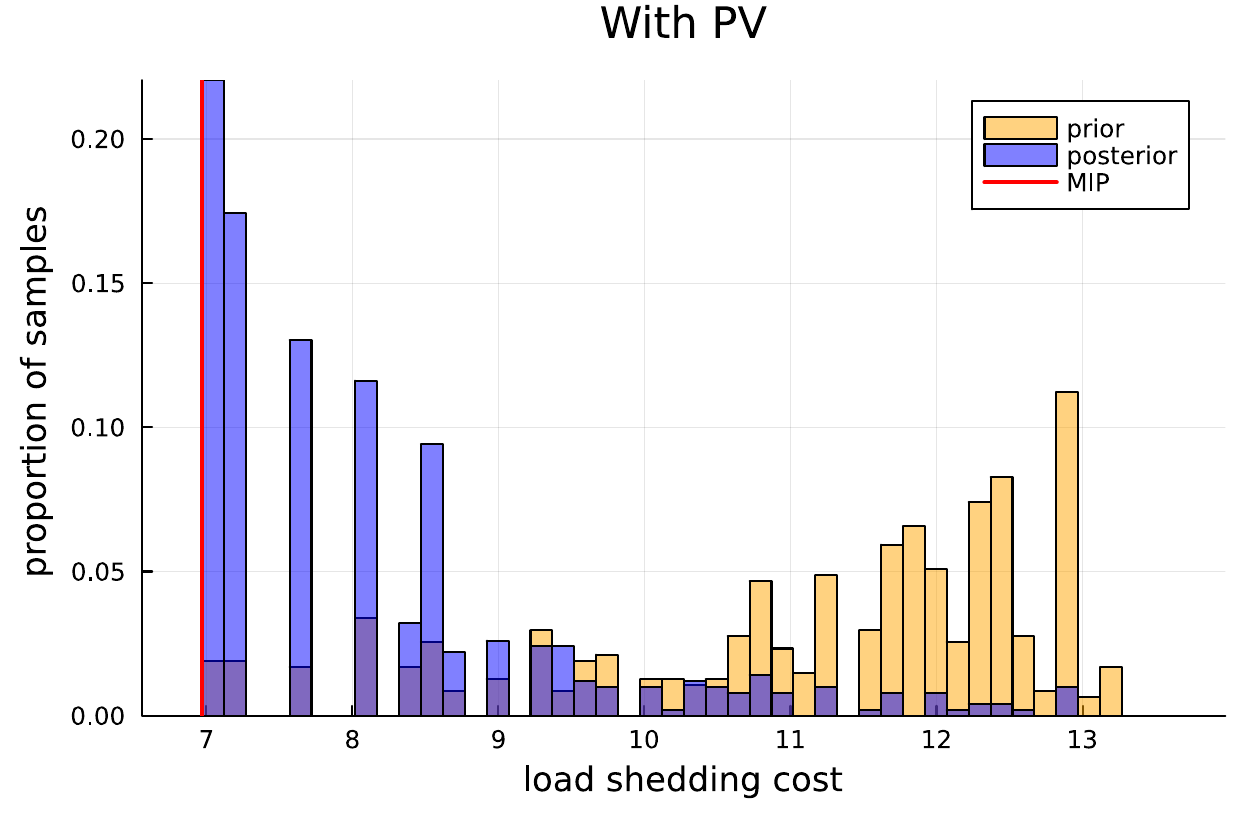}
\caption{Histograms for MLD objectives from 500 samples from the prior (orange) and posterior (blue) samples. The ground-truth MIP objective is indicated in red. Left: No PV, right: PV units.} \label{fig:hist}
\end{figure}

Fig.~\ref{fig:hist} shows histograms of the prior and posterior MLD objectives, computed by adding the stepwise objectives for the MLD problem. The same prior samples are used in each case, which were generated without activating the photovolatic (PV) units. This is a surrogate for solving the DSR problem, with the switch closure patterns fixed by the posterior samples $\mathbf{u}$ rather than determined by a MIP solver. 
While the prior objectives are heavily weighted towards higher-cost closure patterns, the posterior objectives are more concentrated and markedly lower, indicating that Sampling Decisions has helped align the posterior samples in the direction of optimality.\\
{\bf Prior vs. posterior cost.} To compare the prior and posterior objectives, we perform hypothesis tests at significance level $\alpha = 0.05$ as implemented in \textsc{HypothesisTests.jl}. For means, we perform a two-sample student-$T$ test on the means of the prior $\mu_{\rm prior}$ and posterior $\mu_{\rm posterior}$ distributions, respectively. Without PV units, with $H_0: \mu_{\rm prior} = \mu_{\rm posterior}$ and $H_1: \mu_{\rm prior} \neq \mu_{\rm posterior}$, the null hypothesis is rejected with $p < 10^{-9}$, and a 95\% confidence interval for the difference in means is $(0.1438, 0.2772)$. With PV units, the null hypothesis is rejected even more strongly, and a 95\% confidence interval is $(2.873, 3.255)$. In both cases, the mean objective is suggested by the tests to be higher for the prior than the posterior. \\
We also perform an $F$-test to compare the variances of the prior and posterior samples. Without PV units, the ratio between the sample prior and posterior variances $1.19314$, and with $H_0: \sigma^2_{\rm prior}/\sigma^2_{\rm posterior} = 1$ vs. $H_1: \sigma^2_{\rm prior}/\sigma^2_{\rm posterior} \neq 1$, the null hypothesis is mildly rejected with $p = 0.0488$. With PV units, the sample variance ratio is $1.54726$, and the null hypothesis is strongly rejected with $p < 10^{-5}$, suggesting lower variance in the posterior than the prior.\\
It is also instructive to examine the upper tail of the prior and posterior distributions. Without PV units, 104/500 prior samples yield objectives above 13, while only 50/500 posterior samples do. With PV units, the posterior tail is even thinner, with 391/500 prior samples yielding objectives above 10, and only 58/500 posterior samples.\\
{\bf Prior vs. posterior feasibility.} Assume that all paths $\gamma \in \Gamma$ used to construct the prior are feasible, which is true by design in this case study. Then, the prior probability of an infeasible path $\gamma^{\rm in} \not\in \Gamma$ is zero, causing the posterior probability in Eq.~\eqref{eq:soln} to be undefined. Therefore, all samples generated from the posterior are feasible.\\
{\bf Change of variables.} To accommodate varying relative differences between objective values, a change of variables $\tilde{E}(s_T) = (E(s_T) - \underline{E}) / A$ is performed when computing the importance weights in Eq.~\eqref{eq:soln}. This change of variables ensures that the samples are considered on even parity when used in empirically computing the posterior transition probability. It is important to choose $\underline{E}$ to be in the vicinity of the minimum objective value in the prior and posterior samples, and to choose $A$ to reduce the magnitude of the objective values so that exponentiation does not drive $e^{-\tilde{E}(s_T)}$ towards zero. Appropriate choices can be made after computing the respective objectives of the samples. In these experiments, we choose $A = 10^{2}$ and $\underline{E} = 10$.\\
{\bf Run-time.} Excluding first-time compilation by Julia, solving the ground-truth MIP over the 123-bus system with Gurobi takes 0.9 seconds without PV and 8 seconds with PV. By contrast, solving MLD constrained to a sampled switching pattern takes 0.4 seconds without PV and 0.6 seconds with PV, representing at least a 50\% and at most an order of magnitude speedup. While generating samples to construct the prior takes substantially longer, on the order of 5 to 10 minutes, the prior need not be regenerated with each use. The process of generating a single posterior sample takes only roughly 0.01 seconds, i.e., 500 samples of switch closures can be generated in 5 seconds, without any parallelization.

\section{Conclusion}\label{sec:conclusion}
This paper employs Sampling Decisions, a domain-informed generative sampling method, to sample the integer/switching decisions for power distribution system restoration. The method achieves significant improvement in accounting for load/generation uncertainty, reduction in overall solve time, and most importantly, providing operators with not one but multiple samples of reliable switching decisions to choose from. Future work will consider larger networks, greater exploration of uncertainty from loads and DERs, critical comparison with other method alternatives, analysis of sample size requirements, and accounting for additional physical and engineering constraints.

\section*{Acknowledgements}
The authors are grateful to Deepjyoti Deka, David M.~Fobes, and Kaarthik Sundar for insights and encouragement during the course of this work.\\
This work was supported by the U.S. Department of Energy through the Los Alamos National Laboratory. Los Alamos National Laboratory is operated by Triad National Security, LLC, for the National Nuclear Security Administration of U.S. Department of Energy (Contract No. 89233218CNA000001). LA-UR-26-30471.


\end{document}